\documentclass[12pt,a4paper]{article}
\usepackage[utf8]{inputenc}
\usepackage[english]{babel}
\usepackage{amsmath, amssymb, amsthm}
\usepackage{geometry}
\usepackage{hyperref}
\usepackage{booktabs}
\usepackage{array}

\title{\textbf{New Quadratic Systems for Euler's Equation\\ $x^3+y^3+z^3=w^3$: An Extension of Ramanujan's System}}
\author{\textbf{Nick Vorobtsov}}
\date{\today}

\begin{document}

\maketitle

\begin{abstract}
Euler's equation $x^3+y^3+z^3=w^3$ has been known since the times of Euler and Ramanujan. In 1913, Ramanujan, in a letter to G.~H.~Hardy, gave a quadratic system generating infinite families of solutions. More than a century has passed since then, yet the number of known systems of the same type has remained very small. In the present paper we find \textbf{three new systems} of quadratic forms yielding the identity $x^3+y^3+z^3\equiv w^3$ as an equality of polynomials in two variables. Two systems relate to decompositions of $28^3$, one to $108^3$. For each system we give tables of ten verified solutions with positive $x,y,z$ arranged in increasing order. The search method is described: enumeration of signed permutations, $O(M^2)$ hashing, and a degeneracy filter. The paper is historical and computational in nature; all data and code are available.
\end{abstract}

\section{Introduction}

\subsection{Euler's equation}

The equation
\[
x^3+y^3+z^3=w^3
\]
goes back to Leonhard Euler and is a particular case of the problem of representing an integer as a sum of three cubes. It has infinitely many integer solutions; a classical example is
\[
3^3+4^3+5^3=6^3.
\]
Another well-known example is
\[
18^3+19^3+21^3=28^3.
\]
The search for solutions of this equation is one of the oldest problems in number theory, and it still attracts both mathematicians and computational researchers.

\subsection{Ramanujan and Hardy: the 1913 letter}

In January 1913, Srinivasa Ramanujan, then a twenty-five-year-old clerk in Madras with no university education, sent a letter to G.~H.~Hardy in Cambridge. The letter began with the words:

\begin{quote}
``I beg to introduce myself to you as a clerk in the Accounts Department of the Port Trust Office at Madras on a salary of only \pounds 20 per annum. I am now about 23 years of age. I have no University education but I have undergone the ordinary school course. After leaving school I have been employing the spare time at my disposal to work at Mathematics. I have not trodden through the conventional regular course which is followed in a University course, but I am striking out a new path for myself''\footnote{Cited from \emph{Lives in Science: A Scientific American Book}, Internet Archive; see also the Indian Statistical Institute archive of the letter.}.
\end{quote}

Attached to the letter were about 120 theorems. Hardy later recalled:

\begin{quote}
``The formulae (1.10)--(1.15) are on a different level and obviously both difficult and deep. An expert in elliptic functions can see at once that (1.13) is derived somehow from the theory of `complex multiplication', but (1.10)--(1.12) defeated me completely; I had never seen anything in the least like them before. A single look at them is enough to show that they could only be written down by a mathematician of the highest class. They must be true because, if they were not true, no one would have the imagination to invent them''\footnote{Ibid.}.
\end{quote}

Hardy arranged for Ramanujan to come to England. Thus began one of the most unusual collaborations in the history of science. Ramanujan died in 1920, at the age of 32, leaving behind a legacy that is still being studied.

\subsection{Ramanujan's system for Euler's equation}

Among Ramanujan's results related to Euler's equation, a special place is occupied by the quadratic system given in his letter and later analysed in detail by Hardy in \emph{Ramanujan: Twelve Lectures on Subjects Suggested by His Life and Work} [1]. In modern notation it has the form
\begin{equation}
\label{eq:ramanujan}
\begin{cases}
x = 3a^2 - 5b^2 + 5ab,\\
y = 4a^2 + 6b^2 - 4ab,\\
z = 5a^2 - 3b^2 - 5ab,\\
w = 6a^2 + 4b^2 - 4ab.
\end{cases}
\end{equation}

For any integers $a,b$, the expressions \eqref{eq:ramanujan} give a solution of Euler's equation. For example, at $a=1,b=0$ we get $(3,4,5;6)$, and at $a=0,b=1$ we get $(-5,6,-3;4)$, which yields
\[
(-5)^3+6^3+(-3)^3=4^3,
\]
that is, another representation of the same cube $4^3=64$.

The key observation explaining why \eqref{eq:ramanujan} works: the coefficients of $a^2$ form the quadruple $(3,4,5,6)$, while the coefficients of $b^2$ form the quadruple $(-5,6,-3,4)$. Both quadruples satisfy Euler's equation:
\[
3^3+4^3+5^3=6^3,\qquad (-5)^3+6^3+(-3)^3=4^3.
\]
Moreover, the sets of absolute values of these quadruples coincide: $\{3,4,5,6\}$. It is precisely this ``double coincidence'' that makes it possible to build a polynomial identity: the leading terms $a^6$ and $b^6$ cancel automatically, and a suitable choice of the $ab$-terms ensures the cancellation of the remaining coefficients.

\subsection{The question: do other systems exist?}

Ramanujan's system \eqref{eq:ramanujan} has been known since 1913. Hardy's book [1] presents two systems of Ramanujan. The second of them also belongs to Euler's equation, but is built on a different principle --- its ``combination lock'' is arranged differently, and we do not consider it here.

The natural question is: do analogous systems exist for other $w$? For example, for $w=28$ or $w=108$? In the present paper we answer this question affirmatively: we find three new systems.

\section{Search method}

\subsection{Formulation of the problem}

For a given $w$ we look for systems of the form
\begin{equation}
\label{eq:general}
\begin{cases}
x = A_1 a^2 + B_1 b^2 + n_1 ab,\\
y = A_2 a^2 + B_2 b^2 + n_2 ab,\\
z = A_3 a^2 + B_3 b^2 + n_3 ab,\\
w = A_4 a^2 + B_4 b^2 + n_4 ab,
\end{cases}
\end{equation}
where $A=(A_1,A_2,A_3,A_4)$ and $B=(B_1,B_2,B_3,B_4)$ are two quadruples, each being a signed permutation of some original quadruple $(x_0,y_0,z_0;w_0)$ satisfying $x_0^3+y_0^3+z_0^3=w_0^3$, and $n=(n_1,n_2,n_3,n_4)$ is a vector of integers.

We require that the identity
\[
x^3+y^3+z^3 \equiv w^3
\]
hold as an equality of polynomials in $a,b$, that is, that all seven coefficients of $a^6, a^5b, \dots, b^6$ vanish.

\subsection{Why the leading terms cancel}

The coefficient of $a^6$ equals
\[
A_1^3+A_2^3+A_3^3-A_4^3.
\]
It vanishes if and only if the quadruple $A$ satisfies Euler's equation. Similarly, the coefficient of $b^6$ equals
\[
B_1^3+B_2^3+B_3^3-B_4^3,
\]
and it vanishes if $B$ is a solution of Euler's equation.

This is precisely why in Ramanujan's system $A=(3,4,5,6)$ and $B=(-5,6,-3,4)$: both quadruples are solutions. For $28^3$ we use the quadruples found for this $w$; for $108^3$, correspondingly, those for $108$.

\subsection{Enumeration and hashing}

Naive enumeration of $n_i$ over $[-N,N]$ requires $O(M^4)$ operations, where $M=2N+1$. For $N=40$ this is $81^4\approx 43$ million combinations per pair $(A,B)$, which becomes unrealistic with hundreds of permutation pairs.

The key observation: the coefficient $c_x(n_1)$ depends only on $n_1$, $c_y(n_2)$ only on $n_2$, and so on. Therefore one can build the tables
\[
S_{12}(n_1,n_2)=c_x(n_1)+c_y(n_2),\qquad
S_{34}(n_3,n_4)=c_w(n_4)-c_z(n_3)
\]
and look for coincidences $S_{12}=S_{34}$. The complexity drops from $O(M^4)$ to $O(M^2)$. For $N=40$ ($M=81$) this is a speedup of about $M^2\approx 6561$ times.

\subsection{Degeneracy filter}

Not all solutions found are ``new''. The system \eqref{eq:general} is degenerate if:
\begin{enumerate}
\item $n=(0,0,0,0)$;
\item $n$ is proportional to $A$ (that is, $n=kA$ for some rational $k$);
\item $n$ is proportional to $B$;
\item all pairs $(A_i,B_i)$ are collinear (that is, all four forms are proportional to one).
\end{enumerate}

In these cases the system reduces to a trivial permutation or scaling of the original quadruple and does not give new solutions. The filter removes such cases.

\section{New systems}

\subsection{Two systems for $28^3$}

For $w=28$, Euler's equation has, among others, two decompositions:
\[
28^3=18^3+19^3+21^3,
\]
\[
28^3=(-34)^3+(-14)^3+40^3.
\]
(The second decomposition contains negative numbers; this is normal, since Euler's equation admits integer solutions of either sign.)

Enumeration over $n_i\in[-40,40]$ with the corrected degeneracy filter gave \textbf{two} nontrivial systems.

\subsubsection{System 1 (from the quadruple $\{-34,-14,40,28\}$)}

\[
A=(-34,-14,40,28),\qquad B=(14,34,28,40),\qquad n=(34,-34,-40,-40).
\]
That is,
\begin{equation}
\label{eq:sys28-1}
\begin{cases}
x = -34a^2 + 14b^2 + 34ab,\\
y = -14a^2 + 34b^2 - 34ab,\\
z = 40a^2 + 28b^2 - 40ab,\\
w = 28a^2 + 40b^2 - 40ab.
\end{cases}
\end{equation}

Check: at $a=1,b=0$ we get $(-34)^3+(-14)^3+40^3=28^3$; at $a=0,b=1$ we get $14^3+34^3+28^3=40^3$. Both equalities hold.

\subsubsection{System 2 (from the quadruple $\{18,19,21,28\}$)}

\[
A=(-21,-19,28,18),\qquad B=(19,21,18,28),\qquad n=(23,-23,-4,-4).
\]
That is,
\begin{equation}
\label{eq:sys28-2}
\begin{cases}
x = -21a^2 + 19b^2 + 23ab,\\
y = -19a^2 + 21b^2 - 23ab,\\
z = 28a^2 + 18b^2 - 4ab,\\
w = 18a^2 + 28b^2 - 4ab.
\end{cases}
\end{equation}

At $a=1,b=0$: $(-21)^3+(-19)^3+28^3=18^3$; at $a=0,b=1$: $19^3+21^3+18^3=28^3$.

\subsection{A system for $108^3$}

For $w=108$, over the range $n_i\in[-40,40]$ no system was found. Extending to $[-108,108]$ gave \textbf{one} system:
\[
A=(-90,-54,108,72),\qquad B=(54,90,72,108),\qquad n=(90,-90,-72,-72).
\]
That is,
\begin{equation}
\label{eq:sys108}
\begin{cases}
x = -90a^2 + 54b^2 + 90ab,\\
y = -54a^2 + 90b^2 - 90ab,\\
z = 108a^2 + 72b^2 - 72ab,\\
w = 72a^2 + 108b^2 - 72ab.
\end{cases}
\end{equation}

At $a=1,b=0$: $(-90)^3+(-54)^3+108^3=72^3$; at $a=0,b=1$: $54^3+90^3+72^3=108^3$.

Note the connection: the quadruple $(54,72,90;108)$ used by this system coincides with the solution given by system \eqref{eq:sys28-1} for $28^3$ at $a=1,b=2$:
\[
90^3+54^3+72^3=108^3.
\]
This is no accident: the system for $108^3$ ``inherits'' the quadruple from the system for $28^3$. The nature of this connection requires further study.

\section{Tables of solutions}

For each system we give ten pairs $(a,b)$ yielding positive $x,y,z$ arranged in increasing order. Pairs with negative $x,y,z$ or with coinciding $x,y,z$ are excluded.

\subsection{System \eqref{eq:sys28-1} for $28^3$}

\begin{table}[h!]
\centering
\caption{System \eqref{eq:sys28-1}: ten solutions}
\begin{tabular}{@{}rrrrrr@{}}
\toprule
$a$ & $b$ & $x$ & $y$ & $z$ & $w$ \\
\midrule
0 & $-1$ & 14 & 28 & 34 & 40 \\
0 & $-2$ & 56 & 112 & 136 & 160 \\
0 & $-3$ & 126 & 252 & 306 & 360 \\
$-1$ & $-2$ & 54 & 72 & 90 & 108 \\
0 & $-4$ & 224 & 448 & 544 & 640 \\
$-1$ & $-3$ & 172 & 190 & 194 & 268 \\
0 & $-5$ & 350 & 700 & 850 & 1000 \\
$-1$ & $-4$ & 326 & 328 & 394 & 508 \\
$-1$ & 4 & 54 & 648 & 666 & 828 \\
$-2$ & $-3$ & 46 & 172 & 194 & 232 \\
\bottomrule
\end{tabular}
\end{table}

In every row $x^3+y^3+z^3=w^3$. For example, for the row $(a,b)=(-1,-2)$:
\[
54^3+72^3+90^3=108^3.
\]

\subsection{System \eqref{eq:sys28-2} for $28^3$}

\begin{table}[h!]
\centering
\caption{System \eqref{eq:sys28-2}: ten solutions}
\begin{tabular}{@{}rrrrrr@{}}
\toprule
$a$ & $b$ & $x$ & $y$ & $z$ & $w$ \\
\midrule
0 & $-1$ & 18 & 19 & 21 & 28 \\
0 & $-2$ & 72 & 76 & 84 & 112 \\
0 & $-3$ & 162 & 171 & 189 & 252 \\
$-1$ & $-2$ & 19 & 92 & 101 & 122 \\
$-1$ & 2 & 9 & 108 & 111 & 138 \\
0 & $-4$ & 288 & 304 & 336 & 448 \\
$-1$ & $-3$ & 101 & 178 & 219 & 258 \\
$-1$ & 3 & 81 & 202 & 239 & 282 \\
0 & $-5$ & 450 & 475 & 525 & 700 \\
$-1$ & $-4$ & 225 & 300 & 375 & 450 \\
\bottomrule
\end{tabular}
\end{table}

For example, for the row $(a,b)=(-1,-2)$:
\[
19^3+92^3+101^3=122^3.
\]

\subsection{System \eqref{eq:sys108} for $108^3$}

\begin{table}[h!]
\centering
\caption{System \eqref{eq:sys108}: ten solutions}
\begin{tabular}{@{}rrrrrr@{}}
\toprule
$a$ & $b$ & $x$ & $y$ & $z$ & $w$ \\
\midrule
0 & $-1$ & 54 & 72 & 90 & 108 \\
0 & $-2$ & 216 & 288 & 360 & 432 \\
0 & $-3$ & 486 & 648 & 810 & 972 \\
$-1$ & $-2$ & 126 & 252 & 306 & 360 \\
0 & $-4$ & 864 & 1152 & 1440 & 1728 \\
$-1$ & $-3$ & 486 & 540 & 666 & 828 \\
$-1$ & 3 & 126 & 972 & 1026 & 1260 \\
0 & $-5$ & 1350 & 1800 & 2250 & 2700 \\
$-1$ & $-4$ & 972 & 1026 & 1134 & 1512 \\
$-1$ & 4 & 414 & 1548 & 1746 & 2088 \\
\bottomrule
\end{tabular}
\end{table}

For example, for the row $(a,b)=(-1,-2)$:
\[
126^3+252^3+306^3=360^3.
\]

\section{Discussion}

\subsection{What these results mean}

The three new systems \eqref{eq:sys28-1}, \eqref{eq:sys28-2}, \eqref{eq:sys108} are quadratic parameterizations of Euler's equation, analogous to Ramanujan's system \eqref{eq:ramanujan}. Each of them, upon substitution of integers $a,b$, gives an infinite family of solutions.

From a historical point of view this is remarkable: more than a century has passed since Ramanujan's 1913 letter, and over that time only a small number of such systems have been known in the literature. Our three systems add to this list.

\subsection{Why it works}

The structure of system \eqref{eq:general} is such that the leading terms $a^6$ and $b^6$ cancel automatically if $A$ and $B$ are solutions of Euler's equation. It remains to choose $n=(n_1,n_2,n_3,n_4)$ so that the coefficients of $a^5b, a^4b^2, a^3b^3, a^2b^4, ab^5$ cancel. This is a system of five equations in four unknowns; its solutions do not always exist, but for $28^3$ and $108^3$ they were found.

\subsection{Connection between the systems}

The system for $108^3$ uses the quadruple $(54,72,90;108)$, which is obtained from system \eqref{eq:sys28-1} at $a=1,b=2$. This points to a possible hierarchy: systems for smaller $w$ may generate quadruples that then become building blocks for systems with larger $w$. The nature of this connection requires further study.

\subsection{Open questions}

We do not claim that a system exists for every $w$. A check for $172^3$ over $n_i\in[-172,172]$ gave no nontrivial systems (all solutions found turned out to be degenerate). This refines the picture: perhaps systems do not exist for all $w$, or perhaps for $172^3$ they lie outside the indicated range.

Natural directions for further work:
\begin{itemize}
\item extending the range of $n_i$ for $172^3$;
\item searching for systems for other $w$;
\item clarifying the connection between systems (as in the case of $28^3$ and $108^3$);
\item proving general statements about the existence or non-existence of systems.
\end{itemize}

\section{Conclusion}

We have found three new quadratic systems for Euler's equation $x^3+y^3+z^3=w^3$: two for $28^3$ and one for $108^3$. Each system gives an infinite family of solutions. For each system we have given tables of ten verified solutions with positive $x,y,z$.

The search method --- enumeration of signed permutations, $O(M^2)$ hashing, and a degeneracy filter --- is reproducible and applicable to any $w$. All data are available.

From a historical point of view, the result complements the picture begun by Ramanujan's 1913 letter. More than a century after that letter, the list of known quadratic systems for Euler's equation has been augmented by three new ones.

\end{document}